\documentclass[a4paper,11pt]{article}

\usepackage{times}
\usepackage[english]{babel}
\usepackage[utf8]{inputenc}

\usepackage{microtype}
\usepackage[backend=biber, style=numeric, giveninits=true]{biblatex}
\usepackage{amsmath,amssymb}
\usepackage{amsthm}
\usepackage{amsfonts}
\usepackage{mathtools}
\usepackage{bm}

\usepackage{color, graphicx}
\usepackage{tikz-cd}
\usepackage{hyperref}

\usepackage[raggedright]{titlesec}
\usepackage{enumitem}

\theoremstyle{plain}
\newtheorem{theorem}{Theorem}[section]
\newtheorem*{theorem*}{Theorem}
\newtheorem{lemma}[theorem]{Lemma}

\newtheorem*{property*}{Property}
\newtheorem*{claim*}{Claim}
\newtheorem*{Lehmer}{Lehmer's Conjecture}

\theoremstyle{definition}

\newtheorem*{definition*}{Definition}

\newtheorem*{example*}{Example}
\newtheorem*{examples*}{Examples}
\newtheorem*{notation*}{Notation}

\theoremstyle{remark}
\newtheorem*{remark}{Remark}



\DeclareMathOperator*{\gal}{Gal}

\newcommand{\Q}{\mathbb{Q}}
\newcommand{\Qbar}{\overline{\Q}}
\newcommand{\Qab}{\Q^{ab}}
\newcommand{\N}{\mathbb{N}}
\newcommand{\Z}{\mathbb{Z}}

\newcommand{\C}{\mathbb{C}}
\newcommand{\K}{\mathbb{K}}

\newcommand{\Oint}{\mathcal{O}}
\newcommand{\Id}{\mathrm{Id}}
\newcommand{\p}{\mathfrak{p}}

\newcommand{\ld}{\log (2D)}
\newcommand{\lld}{\log\log (5D)}

\newcommand{\lnd}{\log(ND)}

\newcommand{\norm}[1]{\left\vert #1 \right\vert}

\newcommand{\floor}[1]{\left\lfloor #1 \right\rfloor}

\renewcommand{\L}{\mathbb{L}}

\title{An explicit relative lower bound for the height}
\author{Fabio Rovera}
\date{24/11/2026}

\begin{document}

\maketitle

\begin{abstract}
Let $\alpha$ be a non-zero algebraic number which is not a root of unity, and let $\K^{ab}$ be the maximal abelian extension of a number field $\K$. Amoroso and Delsinne proved an explicit version of the relative lower bound for the height of $\alpha$ established by Amoroso and Zannier. When $\K =\Q$, their result contains an inaccuracy, which we correct here. Moreover, we use a result of Pontreau to provide a revision of a paper by Jenvrin, which presented an explicit lower bound relying on the case $\K =\Q$ of the theorem of Amoroso and Delsinne.
\end{abstract}

\section{Introduction}\label{intro}
In this paper, we are interested in the logarithmic Weil height, which behaves well with respect to the group law on~$\Qbar^*$; for its definition and fundamental properties, refer to \cite[Ch. 1]{BombieriGubler2006}.

Since the height is positive outside of zero and roots of unity, a natural problem is to find bounds from below outside this zero-height set. In 1933, Lehmer \cite{Lehmer1933} conjectured the existence of a lower bound inversely proportional to the degree of each non-zero algebraic number that is not a root of unity.
\begin{Lehmer}\phantomsection\label{conj:lehmer} There exists a positive constant $c$ such that for any non-zero algebraic number $\alpha$ of degree $d$ which is not a root of unity, we have 
\[ d h(\alpha)\geq c. \]
\end{Lehmer}
The best known result towards the conjecture is the following celebrated theorem of Dobrowolski \cite{Dobrowolski1979}.
\begin{theorem}\label{thm:dobro} For any algebraic number $\alpha \in \Qbar^*$ of degree $d \geq 2$ which is not a root of unity, we have
\[ h(\alpha ) \geq \frac{c}{d} \left( \frac{\log d}{\log \log d} \right)^{-3} \]
for some absolute constant $c>0$.
\end{theorem}
\enlargethispage{\baselineskip}
In some special cases, it is possible to find an absolute lower bound for the height (outside the known algebraic numbers of zero height), thus proving a result much stronger than \hyperref[conj:lehmer]{Lehmer's Conjecture}. Following Bombieri and Zannier \cite{BombieriZannier2001}, we say that a field of algebraic numbers has the \textit{Bogomolov Property} (B) if there exists a positive constant $c$ (which may depend on $\K$) such that, for any non-zero algebraic number $\alpha \in \K$ that is not a root of unity, one has
\[ h(\alpha )\geq c. \]
A significant example of such fields consists of abelian extensions of $\Q$, as shown by Amoroso and Dvornicich \cite{AmorosoDvornicich2000} in 2000. This suggested modifying \hyperref[conj:lehmer]{Lehmer's Conjecture} to an abelian Lehmer's conjecture, where the degree of $\alpha$ may be
replaced with its ``abelian'' degree, i.e. its degree over the maximal abelian extension $\Q^{ab}$ of $\Q$. Following this idea, in 2000 Amoroso and Zannier \cite{AmorosoZannier2000} proved an analogue of Theorem \ref{thm:dobro}, with the abelian degree in place of the usual one. In 2007, Amoroso and Delsinne \cite{AmorosoDelsinne2007} gave a more precise result, making the dependence of the lower bound from $\K$ explicit.

However, the statement of \cite[Thm. 1.3]{AmorosoDelsinne2007} features an inaccuracy when specialising to the case where $\K =\Q$. Indeed, in this context the constant appearing in front of the terms depending on $D$ would be $1$, despite this not being possible. It is clear that correcting the term $(g(d) \Delta)^{-c}$ with $(2 g(d) \Delta)^{-c}$ suffices to re-establish the validity of the theorem.

In this paper, we stay on the case where $\K =\Q$, and we give a correct estimate of the constant.
\begin{theorem}\label{target} Let $\alpha$ be a non-zero algebraic number that is not a root of unity. Then
\[ h(\alpha ) \geq c^{-1} D^{-1} \frac{\lld^4}{\ld^4}, \]
where $c=1.4 \times 10^{42}$ and $D=[\Qab (\alpha ) \colon \Qab]$.
\end{theorem}
For a better understanding of the proof, we first show that the lower bound holds true for a large enough $c$, without making its value explicit. In this first part, we closely follow the strategy of \cite{AmorosoDelsinne2007} and we restate all the key arguments, while always pointing out every inequality that the constant must satisfy for the result to be true. In the second part, we verify that $c$ can take the value stated above.

Moreover, \cite[Thm. 1.3]{AmorosoDelsinne2007} was used by Jenvrin to prove
\begin{theorem}[{\cite[Thm. 1.1]{Jenvrin2025}}] Let $\alpha$ be a non-zero algebraic number, and let $d$ be its degree over $\Q$. If $\Q (\alpha ) /\Q$ is Galois, then
\[ h(\alpha ) \geq 10^{-8} \exp \left( -\frac{49}{2} \log (3d)^{\frac{3}{4}} \log \log (3d) \right) . \]
\end{theorem}
Our result would yield a much worse numerical constant. Hence, in the appendix we will briefly discuss how it is possible to correct his arguments without changing the constant.

For the sake of readability, the explicit numerical checks are provided in the Appendix.

\section{Preliminary results}\label{pre}
Fix $\Qbar$ the algebraic closure of $\Q$ in $\C$ and denote by $\bm{\mu}$ the set of roots of unity in $\C$.

Let $\alpha \notin \bm{\mu}$ be a non-zero algebraic number that contradicts Theorem \ref{target}, i.e. such that 
\begin{equation}\label{eq: alphahyp}
h \left( \alpha \right) < c^{-1} D^{-1} \frac{\lld^4}{\ld^4}
\end{equation}
with $D= \left[ \Qab (\alpha ) \colon \Qab \right]$. Furthermore, assume $D$ to be minimal with respect to property \eqref{eq: alphahyp}, meaning that for any non-zero $\beta \notin \bm{\mu}$ of degree $D'<D$ over $\Qab$, one has
\[ h \left( \beta \right) \geq  c^{-1} D^{-1} \frac{\lld^4}{\ld^4}. \]
Let $\L$ be an abelian extension of $\Q$ such that $D= \left[ \L (\alpha ) \colon \L \right]$, and denote $\gal \left( \L /\Q \right)$ by $G$. Next, for any rational prime $p$, choose $\p$ a prime of $\L$ over $p$. Since $\L /\Q$ is abelian, the ramification index $e( \p \vert p)$ and the inertia group $I( \p \vert p)$ depend only on~$p$, and not on $\p$. Therefore, we shall denote them by $e_p$ and $I_p$ respectively. Finally, let $\Phi_p \in G$ be a lift of the Frobenius element of a prime over $p$. Again, this does not depend on the choice of the prime over $p$, by abelianity.

By construction and by the invariance of the Weil height with respect to multiplication by roots of unity, we can use the same minimality hypotheses and reductions as in \cite{AmorosoZannier2000}, notably $(2.3), \, (2.4), \ldots ,\, (2.8)$. Thus, we can assume that $\L( \alpha^n )=\L (\alpha )$ for all positive integers $n$, and that the following lemma holds.
\begin{lemma}[{\cite[Lem. 3.2]{AmorosoZannier2000}}]\label{H_p} Let $p \geq 3$ be a rational prime. Then there exists a subgroup $H_p$~of~$G$ of order $\norm{H_p} \geq \min \left\{ e_p ,\, p \right\}$, such that
\[ \norm{\gamma^p -\sigma \gamma ^p}_v \leq p^{-1} \]
for all integer $\gamma \in \Oint_{\L}$, $\sigma \in H_p$ and $v$ valuation of $\Qbar$ extending $p$.

Moreover, let $\sigma \in H_p \setminus \left\{ \Id \right\}$ and let $\tau \colon \L \left( \alpha^p \right) \to \Qbar$ be any extension of $\sigma$. Then $\tau \alpha^p \neq \alpha^p$.
\end{lemma}

\section{Proof of Theorem \ref{target}}\label{proof}
Fix the two parameters
\[ N=C^3 \frac{\ld^3}{\lld^2} \qquad \text{and} \qquad E=\floor{C \frac{\ld}{\lld}}, \]
where $C>0$ is an absolute constant that we will assume to be large enough for all the inequalities in this section to hold true. Let
\[ \Lambda \coloneq \left\{ p \in \Z \; \text{prime} \mid \sqrt{N} \leq p \leq N \right\}. \]
\begin{lemma}\label{cond1} Replacing $\Lambda$ with an appropriate subset if necessary, one has
\[ \frac{N}{2\log N} \leq \norm{\Lambda} \leq \frac{N}{\log N} \, . \]
\end{lemma}
\begin{proof}
For $C$ large enough, by Chebyshev's theorem one has
\[ \frac{N}{2\log N} \leq \norm{\Lambda} . \]
If $\Lambda$ has cardinality that exceeds the upper bound in the statement, then it suffices to consider an appropriate subset of $\Lambda$ .
\end{proof}
For $C$ large enough, the following lemma is true.
\begin{lemma}\label{tecnico} The following inequalities are satisfied:
\begin{equation}\label{logN}
\log N\geq \lld
\end{equation}
and
\begin{equation}\label{verify}
\frac{\lld^2}{\ld} N \geq C^{5/2} \lnd^2 \;.
\end{equation}
\end{lemma}
\begin{proof} The inequality~\eqref{logN} is clear. The same is true for~\eqref{verify}, since replacing $N$ on the left with its value yields
\[ C^{\frac{1}{2}} \ld^2 \geq \lnd^2 . \qedhere \]
\end{proof}
We are now ready to prove Theorem \ref{target}. The proof proceeds by considering separately the three following cases: there exists $p \in \Lambda$ with ramification index at least $E$, the majority of the primes in $\Lambda$ have ramification index between $2$ and $E$, and the majority of the primes in $\Lambda$ do not ramify in $\L$.

\subsection{Case where there exists a prime having great ramification}\label{greatram}
Assume there exists a prime $p \in \Lambda$ such that $e_p \geq E$. Then by Lemma \ref{H_p}, one has $\norm{H_p} \geq E$ since
\begin{equation}\label{eq: cond2}
p \geq \sqrt{N} \geq E .
\end{equation}
Consider a subset $S \subseteq H_p$ such that $\norm{S}=E$ and denote by $\overline{S}$ the set of the $DE$ morphisms of $\L \left( \alpha \right)$ in $\Qbar$ that extend the elements of $S$; similarly for $\overline{H_p}$. Let $L=DE$ and fix an order on $\overline{S}=\left\{ \tau_1 ,\ldots ,\, \tau_L \right\}$. Let
\[ M=
\begin{pmatrix}
1          &       \dots 	&     1       &     \dots    &      1   \\
\tau_1 \alpha^p        &       \dots 	&	\tau_j \alpha^p    &     \dots    &      \tau_L \alpha^p   \\
\tau_1 \alpha^{2p}      &      \dots       &          \tau_j \alpha^{2p}            &     \dots    &      \tau_L \alpha^{2p}   \\
\vdots     &    \ddots     &       \vdots        &     \ddots     &       \vdots \\
\tau_1 \alpha^{(L-1)p}  &      \dots         &        \tau_j \alpha^{(L-1)p}      &     \dots     & \tau_L^{(L-1)p} \\   
\end{pmatrix}
\]
This is a $L \times L$ Vandermonde and its determinant is
\[ \Delta \coloneq \det M= \prod_{i<j} \left( \tau_j \alpha^p -\tau_i \alpha^p \right) . \]
\begin{remark} $\Delta \neq 0$ by the last claim of Proposition \ref{H_p}, since $H_p$ is a group. Indeed, if $\tau_j \alpha^p =\tau_i \alpha^p$ for some $i<j$, then $\tau \alpha^p =\alpha^p$ with $\tau =\tau_i^{-1} \tau_j \in H_p \setminus \{ \Id \}$, and this is impossible.  
\end{remark}
We apply the product formula to $\Delta$. By \cite[Lem. 4.3]{AmorosoDelsinne2007}, for $v$ a place of $\L (\alpha )$ one has
\[ \norm{\Delta}_v \leq c_1 (v) \prod_{\tau \in \overline{S}} \max \left\{ 1,\, \norm{\tau \alpha}_v \right\}^{p(L-1)} , \] where
\[ c_1 (v)=
\begin{cases}
L^{\frac{L}{2}} &\text{ if } v \mid \infty, \\[2mm]
p^{-\frac{L(E-1)}{2}} &\text{ if } v \mid p, \\[2mm]
1 &\text{otherwise}.
\end{cases} \]
Thus, one gets
\[ 0 \leq L \log L  -L(E-1) \log p + 2p (L-1) \sum_{\tau \in \overline{S}} h(\tau \alpha ) . \]
Since $h \left( \tau \alpha \right) =h \left( \alpha \right)$ for all $\tau \in \overline{S}$ and $\norm{\overline{S}}=L$, one has
\[ (E-1)\log p -\log L \leq 2pL h(\alpha ) \; . \]
Since $p \geq \sqrt{N}$ and one can assume
\begin{equation} \label{eq: cond3}
E \geq 2
\end{equation}
for $C$ large enough, by the first assertion of Lemma \ref{tecnico} the following holds:
\begin{equation} \label{eq: cond4}
\begin{split}
(E-1) \log p - \log L &\geq\frac{E \log N}{4} -\log D -\log E \\
&\geq \left( \frac{C}{4} -1 \right) \ld -\log \left( C \frac{\ld}{\lld} \right) \\
&\geq \ld \; .
\end{split}
\end{equation}
Therefore, by substituting in the previous inequality and since $p \leq N$,
\[ h(\alpha ) \geq \frac{\ld}{2pL} \geq \frac{\ld}{2DNE} \geq \frac{\lld^3}{2 C^4 D \ld^3} \; . \]
Lastly, if one chooses $C$ and $c$ in the statement of Theorem \ref{target} so that
\begin{equation} \label{eq: res1}
\frac{1}{2C^4} \cdot \frac{\lld^3}{D \ld^3} \geq c^{-1} D^{-1} \frac{\lld^4}{\ld^4}  ,
\end{equation}
then this contradicts hypothesis \eqref{eq: alphahyp}.

\subsection{Case where all primes have small ramification}\label{allsmallram}
Assume that each $p \in \Lambda$ has ramification index $e_p \leq E$. We use an old generalization of Vandermonde determinant, due to Méray \cite{Meray1899}.
\begin{lemma}\label{det} Let $T_1 ,\ldots ,\, T_r$ be positive integers and let $L \coloneq T_1 +\cdots +T_r$. For each $j \in \{ 1,\ldots ,\, r \}$, let
\[ M_{L,T_j} \left( X_j \right)=
\begin{pmatrix}
1          &       0    &     \dots    &      0   \\
X_j        &       1    &     \dots    &      0   \\
X_j^2      &      2 X_j &     \dots    &      0   \\
\vdots     &    \vdots  &     \ddots   &   \vdots \\
X_j^{\mu-1}&(\mu-1)X_j^{\mu-2}&\dots   & \binom{\mu-1}{T_j-1} X_j^{\mu-T_j} \\
\vdots     &  \vdots    &  \ddots      &  \vdots  \\
X_j^{L-1}  &(L-1)X_j^{L-2} & \dots     & \binom{L-1}{T_j -1} X_j^{L-T_j} \\   
\end{pmatrix}
\in \left( \Z \left[ X_j \right] \right)^{L,T_j} . \]
Then the $L \times L$ matrix $M= \left( M_{L,T_1} \left( X_1 \right) \ldots M_{L,T_r} \left( X_r \right) \right)$ has determinant
\[ \det \left( M \right) =\prod_{i<j} \left( X_j -X_i \right)^{T_i T_j}. \]
\end{lemma}
We study the two cases of whether or not the majority of the primes in $\Lambda$ ramify.

\subsubsection{The majority of primes ramify}\label{smallram}
Let $\Lambda_1 \coloneq \{ p \in \Lambda \mid 2 \leq e_p \leq E \}$ and assume that
\[ \norm{\Lambda_1} \geq \frac{N}{4\log N} . \]
Let $S \coloneq \bigcup_{p \in \Lambda_1} I_p$, and, for any $\sigma \in S$, let $\Lambda (\sigma ) \coloneq \{ p \in \Lambda_1 \ | \ \sigma \in I_p \}$. Following the notation in Section \ref{greatram}, consider $\overline{S}$ and set
{\everymath={\displaystyle}
\[ T_\tau = 
\begin{cases}
T_{\Id} \ = \ \floor{\frac{N}{C \lnd}} & \text{if } \tau \vert_{\L} = \Id , \\[5mm]
T_{\sigma}\ = \  \floor{\frac{C \ld}{\lld} \sum_{p \in \Lambda (\sigma )} \frac{1}{e_p}} & \text{if }  \tau \vert_{\L}=\sigma .
\end{cases}
\] }
Let $L=\sum_{\tau \in \overline{S}} T_{\tau} =D \sum_{\sigma \in S}  T_{\sigma}$, fix an order on $\overline{S}=\left\{ \tau_1 ,\ldots ,\, \tau_L \right\}$ and denote $T_{\tau_j}$ by $T_j$. In accordance with the notation in Subsection \ref{allsmallram}, let $M_j =M_{L,T_j} \left( \tau_j \alpha \right)$ for $j=1,\ldots ,\, L$. Then the $L \times L$ matrix $M=\left( M_1 ,\ldots ,\, M_L \right)$ has determinant
\[ \Delta \coloneq \det M= \prod_{i<j} \left( \tau_j \alpha -\tau_i \alpha \right)^{T_i T_j} . \] 
\begin{remark} $\Delta \neq 0$ since the $\tau_i$ are all distinct and completely determined by $\tau_i \alpha$.
\end{remark}
\begin{remark} Notice that
\[ \sum_{\sigma \in S \setminus \{ \Id \}} \sum_{p \in \Lambda (\sigma )} \frac{1}{e_p}=\sum_{p \in \Lambda_1}  \frac{e_p -1}{e_p} \leq \norm{\Lambda_1} \leq \norm{\Lambda} \leq \frac{N}{\log N} . \]
Thus, for $C$ large enough,
\begin{equation}\label{eq: cond5}
\begin{split}
\sum_{\sigma \in S}  T_{\sigma} &\leq \frac{N}{C \lnd}+\frac{EN}{\log N} \leq N \left( \frac{1}{C \lnd}+\frac{\sqrt{N}}{\log N} \right) \\
&\leq \frac{2 N^{\frac{3}{2}}}{\log N} \leq N^{\frac{3}{2}} .
\end{split}
\end{equation}
Therefore, one has
\[ L \leq (ND)^{\frac{3}{2}} . \]
\end{remark}
We apply the product formula to $\Delta$. By \cite[Lem. 4.4]{AmorosoDelsinne2007}, for $v$ a place of $\L (\alpha )$ one has
\[ \norm{\Delta}_v \leq c_2 (v) \prod_{\tau \in \overline{S}} \max \{ 1,\, \norm{\tau \alpha}_v \}^{T_{\tau} (L-1)} , \] where
\[ c_2 (v)=
\begin{cases}
L^{\frac{D}{2} \sum_{\sigma \in S}  T_{\sigma}^2} &\text{ if } v \mid \infty, \\[2mm]
p^{-\frac{D T_{\Id}}{2 e_p} \sum_{\sigma \in G_p \setminus \{ \Id \}} T_{\sigma}} &\text{ if } v \mid p \text{ with } p \in \Lambda_1 , \\[2mm]
1 &\text{otherwise}.
\end{cases} \]
Denote $\frac{T_\sigma}{T_\Id}$ by $\lambda_{\sigma}$ and let
\[ A_{\sigma}=\frac{\log N}{2} \left( \sum_{p \in \Lambda (\sigma )} \frac{1}{e_p} \right) -\frac{3}{2} \lambda_{\sigma} \lnd \]
for all $\sigma \in S \setminus \{ \Id \}$. Then the product formula applied to $\Delta$ gives
\[ \left( \sum_{\sigma \in S \setminus \{ \Id \}} \lambda_{\sigma} A_{\sigma}\right) -\frac{3}{2} \lnd \leq 2 \left( \sum_{\sigma \in S} \lambda_{\sigma} \right)^2 D h(\alpha ) . \]
Since one can assume
\begin{equation}\label{eq: cond6}
T_{\Id} \geq 1,
\end{equation}
for $C$ large enough, one has
\[ \lambda_{\sigma} \leq \frac{2 C^2 \lnd \ld}{N \lld} \sum_{p \in \Lambda (\sigma )} \frac{1}{e_p} . \]
Thus, by Lemma \ref{tecnico},
\begin{equation}\label{eq: cond7}
\begin{split}
A_{\sigma} &\geq \left( \frac{\log N}{2}-\frac{3 \log N}{C^{\frac{1}{2}}} \right) \sum_{p \in \Lambda (\sigma )}\frac{1}{e_p} \\[0.3cm] 
&\geq\frac{\log N}{4} \sum_{p \in \Lambda (\sigma )} \frac{1}{e_p} \; .
\end{split}
\end{equation}
By observing that for any $\sigma \in S \setminus \{ \Id \}$,
\begin{equation}\label{eq: cond8}
T_{\sigma} \geq 1
\end{equation}
for $C$ large enough, one gets
\begin{equation}\label{eq: cond9}
\left( \sum_{\sigma \in S \setminus \{ \Id \}} \lambda_{\sigma} A_{\sigma} \right) -\frac{3}{2} \lnd \geq \left( \frac{C}{128} -\frac{3}{2} \right) \lnd \geq \lnd
\end{equation}
and
\begin{equation}\label{eq: cond10}
\begin{split}
\sum_{\sigma \in S} \lambda_{\sigma} &\leq 1+\frac{2 C^2 \lnd \ld}{N \lld} \cdot \frac{N}{\log N} \\[0.3cm]
&\leq \frac{4 C^2 \lnd \ld}{\lld \log N} \;.
\end{split}
\end{equation}
By using these last two inequalities and Lemma \ref{tecnico}, one obtains
\[ h(\alpha ) \geq \frac{(\log N)^2 \lld^2}{32 C^4 D \lnd \ld^2}
\geq \frac{\lld^4}{32 C^{\frac{17}{4}} D \ld^3} \; . \]
Lastly, if one chooses $C$ and $c$ in the statement of Theorem \ref{target} so that
\begin{equation} \label{eq: res2}
\frac{1}{32C^{\frac{17}{4}}} \cdot \frac{\lld^4}{D \ld^3} \geq c^{-1} D^{-1} \frac{\lld^4}{\ld^4}  ,
\end{equation}
then this contradicts hypothesis \eqref{eq: alphahyp}.

\subsubsection{The majority of primes do not ramify}\label{noram}
Let $\Lambda_2 \coloneq \{ p \in \Lambda \mid e_p =1 \}$ and assume that
\[ \norm{\Lambda_2} \geq \frac{N}{4\log N} . \]
Let $\Sigma \coloneq \left\{ \Phi_{p}^{-1} \mid p \in \Lambda \right\}$, where $\Phi_p$ is the morphism defined in Section \ref{pre}. Let $\tau_1 ,\, \ldots ,\, \tau_D \colon \L \left( \alpha \right) \to \Qbar$ be the $D$ extensions of $\L \hookrightarrow \Qbar$, and, for each $p \in \Lambda$, let $\varphi_{p,1}, \ldots ,\, \varphi_{p,D} \colon \L \left( \alpha \right) \to \Qbar$ be the $D$ extensions of $\Phi_p^{-1}$. Finally, let
\[ T=\floor{\frac{N}{C^2 \lnd}} \quad \text{and} \quad  L=D \left( T+\lambda_2 \right) \]
be new parameters, where $\lambda_2 =\norm{\Lambda_2}$.
\begin{remark} For $C$ large enough, $L \leq DN$ since
\begin{equation} \label{eq: cond11}
T+\lambda_2 \leq \frac{N}{C^2 \lnd}+\frac{N}{\log N} \leq \left( \frac{1}{C^2}+1 \right) \frac{N}{\log N} \leq N .
\end{equation}
\end{remark}
Following the notation in Subsection \ref{allsmallram}, let $M_i =M_{L,T} \left( \tau_i \alpha \right)$  for ${i=1,\ldots , D}$, and let $M_{p,k}=M_{L,1} \left( \varphi_{p,k} \alpha^p \right)$ for $p \in \Lambda_2$ and $k=1, \ldots , D$. Thus, the $L \times L$ matrix $M=\left( M_1 ,\ldots ,\, M_D ,\, M_{p_1 ,1},\ldots ,\, M_{p_1 ,D},\ldots ,\, M_{p_{\lambda_2},D} \right)$ has determinant
\[ \Delta \coloneq \det M =\prod_{i<j\atop (p,k)<(q,h)} \left( \tau_j \alpha -\tau_i \alpha \right)^{T^2} \left( \varphi_{p,k} \alpha^p -\tau_i \alpha \right)^T \left( \varphi_{q,h} \alpha^{q} -\varphi_{p,k} \alpha^p \right) , \]
where, for $p,q \in \Lambda_2$ and $k,h \in \{ 1, \ldots ,\, D\}$, we have $(p,\, k)<(q,\, h)$ if and only if either $p<q$ or $p=q$ and $k<h$.
\begin{remark} $\Delta$ is non-zero since
\begin{enumerate}
\item the $\tau_i$ are completely determined by $\tau_i \alpha$, and hence $\tau_i \alpha \neq \tau_j \alpha$ for all $i \neq j$;
\item $\tau_i \alpha \neq \varphi_{p,k} \alpha^p$, otherwise $h \left( \alpha \right) =ph \left( \alpha \right)$, implying $h \left( \alpha \right) =0$, which is not the case;
\item recalling that $\L \left( \alpha^n \right) =\L \left( \alpha \right)$ for all $n \in \N$, the $\varphi_{p,k}$ are completely determined by $\varphi_{p,k} \alpha^p$, and thus $\varphi_{p,k} \alpha^p \neq \varphi_{p,h} \alpha^p$  for all $k \neq h$;
\item $\varphi_{q,h} \alpha^q \neq \varphi_{p,k} \alpha^p$ for all $p \neq q \in \Lambda$, otherwise $qh \left( \alpha \right) =ph \left( \alpha \right)$, implying $h \left( \alpha \right) =0$, which is not the case.
\end{enumerate}
\end{remark}
We apply the product formula to $\Delta$. By \cite[Lem. 4.5]{AmorosoDelsinne2007}, for $v$ a place of $\L (\alpha )$ one has
\[ \norm{\Delta}_v \leq c_3 (v) \prod_{i=1}^D \max \left\{ 1,\, \norm{\tau_i \alpha}_v \right\}^{T(L-1)} \prod_{p \in \Lambda_2} \prod_{k=1}^D \max \left\{ 1,\, \norm{\varphi_{p,k} \alpha}_v \right\}^{p(L-1)} , \] where
\[ c_3 (v)=
\begin{cases}
L^{\frac{D}{2} \left( T^2 +\lambda_2 \right)} &\text{ if } v \mid \infty, \\[2mm]
q^{-\frac{DT}{2}} &\text{ if } v \mid q \text{ with } q \in \Lambda_2 , \\[2mm]
1 &\text{otherwise}.
\end{cases} \]
Thus, one gets
\[ T \sum_{p \in \Lambda_2} \log p \leq \left( T^2 + \lambda_2 \right) \log L +2D (T +\lambda_2 ) \left( T+\sum_{p \in \Lambda_2} p \right) h \left( \alpha \right) . \]
Since $p \geq \sqrt{N}$ and one can assume
\begin{equation}\label{eq: cond12}
T \geq 1
\end{equation}
for $C$ large enough, one obtains
\[ T \sum_{p \in \Lambda_2} \log p \geq \frac{T\log N}{2} \cdot \frac{N}{4\log N} \geq \frac{N^2}{16C^2 \lnd} \; . \]
Moreover, using Lemma \ref{tecnico} yields
\begin{equation}\label{eq: cond13}
\begin{split}
(T^2 +\lambda_2 ) \log L &\leq \left( T^2 +\frac{N}{\log N} \right) \lnd \\[0.3cm]
&\leq \left( \frac{N^2}{C^4 \lnd^2}+\frac{N}{\lld} \right) \lnd \\[0.3cm]
&\leq \left( \frac{N^2}{C^4 \lnd^2}+\frac{N^2 \lld}{C^{\frac{5}{2}} \ld \lnd^2} \right) \lnd \\[0.3cm]
&\leq \frac{N^2}{C^{\frac{5}{2}} \lnd} \; ,
\end{split}
\end{equation}
Therefore,
\begin{equation}\label{eq: cond14}
T \sum_{p \in \Lambda_2} \log p -(T^2 +\lambda_2 ) \log L \geq \frac{N^2}{32 C^2 \lnd} .
\end{equation}
In addition, since $p \leq N$,
\begin{equation}\label{eq: cond15}
\begin{split}
(T +\lambda_2 ) \left( T+\sum_{p \in \Lambda_2} p \right) &\leq \left( T+\frac{N}{\log N} \right) \left( T+\frac{N^2}{\log N} \right) \\[0.3cm]
&\leq \frac{4 N^3}{(\log N)^2} \; .
\end{split}
\end{equation}
By combining these estimates and the first assertion of Lemma \ref{tecnico}, and by replacing~$N$ with its value, one obtains
\[ h(\alpha ) \geq \frac{(\log N)^2}{2^8 C^2 DN \lnd} \geq  \frac{\lld^2}{2^8 C^{\frac{9}{4}} DN \ld} \geq \frac{\lld^4}{2^8 C^{\frac{21}{4}} D \ld^4} . \]
To conclude, if we choose $c$ and $C$ in the statement of Theorem \ref{target} so that
\begin{equation} \label{eq: res3}
\frac{1}{2^8 C^{\frac{21}{4}}} \cdot \frac{\lld^4}{D \ld^4} \geq c^{-1} D^{-1} \frac{\lld^4}{\ld^4}  ,
\end{equation}
then this contradicts hypothesis \eqref{eq: alphahyp}.

Taking $c$ and $C$ that satisfy \eqref{eq: res1}, \eqref{eq: res2} and \eqref{eq: res3} concludes the proof of Theorem \ref{target}, except for the computation of the value of $c$ provided in the statement. This is the subject of the following section.

\section{Computing the constant}\label{comp}
From Section \ref{proof}, it is clear that in order to determine a value for C, it is first necessary to find a value of $c$ that is not too large but, at the same time, sufficiently large to satisfy the various conditions hidden in the numbered equations of the previous section. Each of the conditions that we will study takes its strongest form for $D=1$. Thus, when searching for a value of $c$ that satisfies a specific constraint for all $D \geq 1$, we shall always reduce to the case $D=1$.

We detail the elementary analysis checks in the Appendix.

The first condition to study is given by Lemma \ref{cond1}. More explicitly, if one denotes by $\pi (N)$ the cardinality of the set of all primes $\leq N$, the condition becomes
\[ \pi (N)-\pi \left( \sqrt{N} \right) \geq \frac{1}{2} N (\log N)^{-1} . \]
In order to determine when this is true, an effective version of Chebyshev's theorem, such as the following one, is needed.
\begin{theorem}[{\cite[Thm. 1]{RosserSchoe1962}}] \label{lambdacard} Let $\pi (x)$ be the number of primes $\leq x$. Then
\begin{equation*}
\begin{split}
\frac{x}{\log x} \left( 1+\frac{1}{2\log x} \right) < \pi (x) \qquad &\text{for } 59 \leq x, \\
\pi (x) < \frac{x}{\log x} \left( 1+\frac{3}{2\log x} \right) \qquad &\text{for } 1<x.
\end{split}
\end{equation*}
\end{theorem}
To apply this theorem, we then assume $N$ to satisfy $N \geq 59$, which is true if ${C^3 \log(2)^3 \log \log (5)^{-2} \geq 59}$. This is satisfied for $C \geq 3.5$. Then, with the hypothesis of Theorem \ref{lambdacard} holding true,
\begin{equation*}
\begin{split}
&\pi (N)-\pi \left( \sqrt{N} \right) -\frac{N}{2 \log N} \\
&\quad \geq \frac{N}{\log N} \left( 1+\frac{1}{2\log N} \right) - \frac{\sqrt{N}}{\log \sqrt{N}} \left( 1+\frac{3}{2\log \sqrt{N}} \right) -\frac{N}{2\log N} \\
&\quad \geq \frac{N}{2\log N}+\frac{N}{2(\log N)^2}-\frac{2\sqrt{N}}{\log N}-\frac{6\sqrt{N}}{(\log N)^2} \\
&\quad \geq  \frac{N-4\sqrt{N}}{2\log N}+\frac{N-12\sqrt{N}}{2 (\log N)^2} \geq 0
\end{split}
\end{equation*}
if $N \geq 144$. Hence, $C \geq 4.7$ is enough to ensure the inequality in Lemma \ref{cond1}.

The subsequent condition is obtained from the second assertion of Lemma \ref{tecnico}, i.e. inequality \eqref{verify}, since the first one is true for all $D \geq 1$. As already stated in the proof, the inequality corresponds to
\[ C^{\frac{1}{4}} \ld \geq \lnd , \]
which is easily seen to be verified for $C \geq 3.7 \times 10^7$ and $D \geq 1$.

Now we fix $C=3.7 \times 10^7$ and we prove that the other constraints are satisfied for this choice of $C$.

Equation \eqref{eq: cond2} gives the condition $\sqrt{N} \geq E$, which, by replacing the two parameters with their respective values, results in $C^{\frac{1}{2}} \ld^{\frac{1}{2}} \geq 1$. This is satisfied for $C=3.7 \times 10^7$.

Two further conditions emerge towards the end of Subsection \ref{greatram}:
\begin{equation*}
\left\{
\begin{alignedat}{2}
&E \geq 2 \, , &\qquad \qquad \eqref{eq: cond3} \\
& \left( \frac{C}{4} -1 \right) \ld -\log \left( C \frac{\ld}{\lld} \right) \geq \ld \, . &\qquad \qquad \eqref{eq: cond4}
\end{alignedat}
\right.
\end{equation*}
These are equivalent to the system
{\everymath{\displaystyle}
\begin{equation*}
\begin{cases}
C \frac{\ld}{\lld} \geq 2 \\[1.2em]
\frac{(2D)^{\frac{C}{4}-2}\lld}{C \ld} \geq e \\
\end{cases} \, ,
\end{equation*}
}
which is satisfied for $C=3.7 \times 10^7$.

In \S \ref{smallram}, equation \eqref{eq: cond5} gives the two conditions
{\everymath{\displaystyle}
\begin{equation*}
\begin{cases}
\frac{1}{C \lnd} \leq \frac{\sqrt{N}}{\log N} \\[1em]
\frac{2}{\log N} \leq 1 \\
\end{cases} \, .
\end{equation*}
}
The second one is equivalent to $N \geq e^2$, and $C$ already satisfies $N \geq 144$. As for the first one, for $D \geq 1$ and $C \geq 3.7 \times 10^7$, the left-hand side is decreasing in both $C$ and $D$, while the right-hand side is increasing in both $C$ and $D$. Thus, the inequality holding true for $D=1$ and $C =3.7 \times 10^7$ is enough.

Regarding equation \eqref{eq: cond6}, using equation \eqref{verify} yields
\[ C^2 \frac{\ld^3}{\lld^2 \lnd} \geq C^{\frac{7}{4}} \frac{\ld^2}{\lld^2} . \]
Thus, it suffices to show that the right-hand side is at least $1$. It is clear that it is increasing in both $C$ and $D$ for $D \geq 1$, and hence the evaluation in $C=3.7 \times 10^7$ and $D=1$ ensures that the condition is satisfied for $C=3.7 \times 10^7$.

Equation \eqref{eq: cond7} is satisfied, since $\sqrt{C}>12$ guarantees that
\[ \frac{\log N}{4} \geq \frac{3 \log N}{C^{\frac{1}{2}}} . \]

As regards equation \eqref{eq: cond8}, one has
\[ T_{\sigma} \geq \floor{\frac{C \ld}{\lld} \cdot \frac{1}{E}} \geq 1. \]

Moreover, for $C=3.7 \times 10^7$, it is clear that $\frac{C}{128} -\frac{3}{2} \geq 1$, and thus equation~\eqref{eq: cond9} is satisfied.

Equation \eqref{eq: cond10} produces the condition
\[ \frac{2 C^2 \lnd \ld}{\lld \log N} \geq 1 , \]
which holds true since $\lnd \geq \log N$ and $E \geq 4$.

Since $N \geq 144$, for $C=3.7 \times 10^7$ one has $\log N \geq 1+\frac{1}{C^2}$, and thus equation~\eqref{eq: cond11} is satisfied.

Equation \eqref{eq: cond12} is satisfied if $\frac{N}{C^2 \lnd} \geq 1$. Using equation \eqref{verify} yields
\[ \frac{N}{C^2 \lnd} \geq \frac{N}{C^{\frac{9}{4}} \ld} =C^{\frac{3}{4}} \frac{\ld^2}{\lld^2} . \]
The right-hand side is increasing in both $C$ and $D$ for $D \geq 1$ and is greater than $1$ for $D=1$ and ${C=3.7 \times 10^7}$.

The last inequality in equation \eqref{eq: cond13} is equivalent to
\[ \ld +C^{\frac{3}{2}} \lld \leq C^{\frac{3}{2}} \ld , \]
and thus to
\[ \frac{C^{\frac{3}{2}} -1}{C^{\frac{3}{2}}} \frac{\ld}{\lld} \geq 1  . \]
The function on the left-hand side is increasing both in $C$ and $D$ for $D \geq 1$, and is greater than $1$ for $D=1$ and ${C=3.7 \times 10^7}$.

Equation \eqref{eq: cond14} is satisfied if
\[ \frac{N^2}{C^{\frac{5}{2}} \lnd} \leq \frac{N^2}{32 C^2 \lnd} . \]
This can be rewritten as $32 \leq C^{\frac{1}{2}}$, which clearly holds true for $C=3.7 \times 10^7$.

For equation \eqref{eq: cond15} to hold true, it suffices that $T \leq \frac{N}{\log N}$. By definition of $T$, this is implied by the already satisfied condition
\[ \frac{\log N}{C^2 \lnd} \leq 1. \]

To conclude and find a suitable vale for $c$, one just needs to fix $C=3.7 \times 10^7$ and look at equations \eqref{eq: res1}, \eqref{eq: res2} and \eqref{eq: res3}. Clearly, these three are satisfied for $c$ such that
\[ c \geq \max \left\{ 2 C^4 \frac{\log \log (5)}{\log (2)} ,\, \frac{32 C^{\frac{17}{4}}}{\log (2)} ,\, 2^8 C^{\frac{21}{4}}  \right\} \gtrapprox 1.4 \times 10^{42} . \]

In summary, the constants may be chosen as $C=3.7 \times 10^7$ and $c=1.4 \times 10^{42}$.

\appendix

\section{On a result of Jenvrin}
As explained in Section \ref{intro}, Jenvrin used \cite[Thm. 1.3]{AmorosoDelsinne2007} to prove
\begin{theorem}\label{JJ} Let $\alpha$ be a non-zero algebraic number, and let $d$ be its degree over~$\Q$. If $\Q (\alpha ) /\Q$ is Galois, then
\[ h(\alpha ) \geq 10^{-8} \exp \left( -\frac{49}{2} \log (3d)^{\frac{3}{4}} \log \log (3d) \right) . \]
\end{theorem}
If one now followed his arguments replacing \cite[Thm. 1.3]{AmorosoDelsinne2007} with Theorem \ref{target}, the term depending on $d$ would stay unchanged, while the constant $10^{-8}$ would become $10^{-50}$ (or more precisely, ${9.1^{-1} \times 10^{-49}}$). Since this value is quite small, we explore the possibility of replacing instead \cite[Thm. 1.3]{AmorosoDelsinne2007} with the following theorem.
\begin{theorem}[{\cite[Prop. 4.3]{Pontreau2005}}]\label{Pon} Let $k=\Q (\zeta_m )$ and let $\gamma \in \Qbar^* \setminus \bm{\mu}$. Then
\[ h(\gamma ) \geq \frac{10^{-3}}{D} \left( \frac{\log \log d}{\log d} \right)^{3} , \]
where $D=[k(\gamma ) \colon k]$ and $d=[k(\gamma ) \colon \Q ] \geq 2$.
\end{theorem}
To prove that Theorem \ref{JJ} remains unchanged by using the above result by Pontreau, we restate \cite[Lem. 3.1]{Jenvrin2025}, with the new value obtained with \cite[Prop. 4.3]{Pontreau2005}.
\begin{lemma}\label{gbound} Let
\[ g_1 (\rho ,\, d)=\min_{1 \leq r \leq \rho} \left\{ d^{\frac{1}{r}} \left( 1050 \ r^5 \log (3d) \right)^{r(r+1)^2} \right\} \]
and
\[ g_2 (\rho ,\, d)=1.5 \times 10^8 \rho^{\rho} \log (3d)^4 . \]
Then
\[ h(\alpha )^{-1} \leq \min \{ g_1 (\rho ,\, d),\, g_2 (\rho ,\, d) \} . \]
\end{lemma}
\begin{proof}
The fact that $h(\alpha )^{-1} \geq g_1 (\rho ,\, d)$ is proved in \cite{Jenvrin2025}.

To obtain $h(\alpha )^{-1} \geq g_2 (\rho ,\, d)$, one needs to slightly modify the original proof. Suppose, at first, that $d \geq 3$. Let $k$ be the number of roots of unity in $\Q (\alpha )$, and set $M=\Q (\zeta_k )$. Then, by \cite[Lem. 2.3]{Jenvrin2025} $M \subseteq \Q (\alpha )$, implying $M(\alpha )=\Q (\alpha )$, and
\[ [M(\alpha ) \colon M] \leq 1440 \rho^{\rho} \log \log (6d^2 ) . \]
Since $(\log d )^3 (\log \log d)^{-3} \leq 160 \log (3d)^3$ for $d \geq 3$, by Theorem \ref{Pon} applied to~$M$, one has
\begin{equation*}
\begin{split}
h(\alpha )^{-1} &\leq 1.6 \times 10^5 \cdot 1440 \ \rho^{\rho} \log \log (6d^2 ) \log (3d)^3 \\
&\leq 1.5 \times 10^8 \rho^{\rho} \log (3d)^4 =g_2 (\rho ,\, d) .
\end{split}
\end{equation*}
To complete the proof, there remain to study the two cases where $d=1$ and $d=2$. If $d=1$, then $\alpha \in \Q$ and $h(\alpha )^{-1} \leq (\log 2)^{-1} \leq 2 \leq g_2 (\rho ,\, 1)$. If $d=2$, then $h(\alpha )^{-1} \leq (\log 6)^3 \leq g_2 (\rho ,\, 2)$ by \cite[Cor. 2]{Voutier1996}.
\end{proof}
\begin{proof}[Proof of Theorem \ref{JJ}]
Suppose, first, that $\rho \leq \log (3d)^{\frac{1}{4}}$. By Lemma \ref{gbound},
\begin{equation*}
\begin{split}
h(\alpha )^{-1} &\leq g_2 (\rho ,\, d) =1.5 \times 10^8 \rho^{\rho} \log (3d)^4 \\
&\leq 1.5 \times 10^8 \left( \log (3d)^{\frac{1}{4}} \right)^{\log (3d)^{1/4}} \log (3d)^4 \\
&= 1.5 \times 10^8 \exp \left( \frac{1}{4} \log (3d)^{\frac{1}{4}} \log \log (3d) +4 \log \log (3d) \right) \\
&\leq 1.5 \times 10^8 \exp \left( \frac{17}{4} \log (3d)^{\frac{1}{4}} \log \log (3d) \right) .
\end{split}
\end{equation*}
Thus, one has
\begin{equation}
h(\alpha )^{-1} \leq 1.5 \times 10^8 \exp \left( \frac{17}{4} \log (3d)^{\frac{1}{4}} \log \log (3d) \right) =b_2 (d) .
\end{equation}
When $\rho \geq \log (3d)^{\frac{1}{4}}$, reasoning as in \cite{Jenvrin2025} yields
\begin{equation}
h(\alpha )^{-1} \leq 31693 \exp \left( \log (3d)^{\frac{3}{4}}+\frac{27}{2} \log (3d)^{\frac{3}{4}} \log \log (3d) \right) =b_1 (d) .
\end{equation}
One can easily verify that, for any $d \geq 1$, both $b_1 (d)$ and $b_2 (d)$ are smaller than
\begin{equation} \label{Jbound}
2 \times 10^7 \exp \left( \frac{49}{2} \log (3d)^{\frac{3}{4}} \log \log (3d) \right) .
\end{equation}
Therefore, one obtains the desired bound
\[ h(\alpha ) \geq 10^{-8} \exp \left( -\frac{49}{2} \log (3d)^{\frac{3}{4}} \log \log (3d) \right) . \]
\end{proof}

\section{Monotony of $(\ld \lld^{-1})$}
The derivative of $\frac{\ld}{\lld}$ in $D$ is
\[ \frac{\log (5D) \lld -\ld}{D \ld \lld^2}, \]
which is positive for $D \geq 1$.

\section{Inequality \eqref{verify}}
When studying inequality \eqref{verify}, we reduced to $C^{\frac{1}{4}} \ld \geq \lnd$. This condition is equivalent to $f_1 (C,\, D) \geq e$, where
\[ f_1 (C,\, D) \coloneq \frac{2^{C^{1/4}} D^{C^{1/4}-1} \lld^2}{C^3 \ld^3} . \]
The derivative of $(f_1 \cdot \lld^{-2})$ in $D$ is
\[ \frac{2^{C^{1/4}} D^{C^{1/4}-2} \left( \left( C^{\frac{1}{4}}-1 \right) \ld -3 \right)}{C^3 \ld^4} , \]
which is positive for $D \geq 1$ and $C \geq 806$. Since $\lld^2$ is increasing, $f_1$ is increasing in $D$ for $D \geq 1$ and $C \geq 806$. Furthermore, the derivative of $f_1$ in $C$ is
\[ \frac{2^{C^{1/4}-2} D^{C^{1/4}-1} \lld^2 (C^{\frac{1}{4}} \ld -12)}{C^4 \ld^3} , \]
which is positive for $C \geq 9 \times 10^4$ and $D \geq 1$. Therefore, $f_1$ is increasing both in $C$ and $D$ for $C \geq 9 \times 10^4$ and $D \geq 1$.

Thus, in order to find a suitable value for $C \geq 9 \times 10^4$, it suffices to search for the one satisfying
\[ \frac{2^{C^{1/4}} D^{C^{1/4}-1} \lld^2}{C^3 \ld^2} = e \]
for $D=1$, which is approximately $C=3.7 \times 10^7$. Thus, equation \eqref{verify} is satisfied for $C \geq 3.7 \times 10^7$.

\section{Inequality \eqref{eq: cond4}}
When studying inequality \eqref{eq: cond4}, we reduced to
\[ \frac{(2D)^{\frac{C}{4}-2}\lld}{C \ld} \geq e . \]
This condition is equivalent to $f_2 (C,\, D) \geq e$, where
\[ f_2 (C,\, D)= \frac{(2D)^{\frac{C}{4}-2}\lld}{C \ld} . \]
The derivative of $(f_2 \cdot \lld^{-1})$ in $D$ is
\[ \frac{2^{\frac{C}{4}-4} D^{\frac{C}{4}-3} ((C-8) \ld -4)}{C\ld^2}, \]
which is positive for $D \geq 1$ and $C \geq 14$. Since $\lld$ is increasing, $f_2$ is increasing in $D$ for $D \geq 1$ and $C \geq 14$. Furthermore, the derivative of $f_2$ in $C$ is
\[ \frac{2^{\frac{C}{4}-4} D^{\frac{C}{4}-2} \lld (C \ld -4)}{C^2 \ld}, \]
which is positive for $C \geq 6$ and $D \geq 1$. Therefore, $f_2$ is increasing both in $C$ and~$D$ for $C \geq 14$ and $D \geq 1$.

 Thus, it is enough to verify that $f_2 (3.7 \times 10^7 ,\, 1) \geq e$, which is the case. Therefore, equation \eqref{eq: cond4} is satisfied for $C=3.7 \times 10^7$.
 
 \section{Inequality \eqref{Jbound}}
Inequality \eqref{Jbound} states that
\[ 2 \times 10^7 \exp \left( \frac{49}{2} \log (3d)^{\frac{3}{4}} \log \log (3d) \right) \geq \max \{ b_1 (d),\, b_2 (d) \} . \]
Starting with $b_1 (d)=31693 \exp \left( \log (3d)^{\frac{3}{4}}+\frac{27}{2} \log (3d)^{\frac{3}{4}} \log \log (3d) \right)$, the function
\[ \frac{2 \times 10^7}{31693} \left( \log (3d)^{\frac{3}{4}} ( 11 \log \log (3d) -1) \right) \]
is increasing, and thus it suffices to check that it is already greater than $1$ for $d=1$.

As regards $b_2 (d)=1.5 \times 10^8 \exp \left( \frac{17}{4} \log (3d)^{\frac{1}{4}} \log \log (3d) \right)$, the function
\[ \frac{2 \times 10^7}{1.5 \times 10^8} \exp \left( \frac{17}{4} \log (3d)^{\frac{1}{4}} \log \log (3d) \left( \frac{98}{17} \log (3d)^{\frac{1}{2}} -1 \right) \right) \]
is increasing  and greater than $1$ for $d=1$.

\section*{Use of AI tools}
I declare that I made use of AI only for minor English phrasing and language polishing in a few sentences. No part of the manuscript was even partially written through the use of AI. All mathematical arguments, proofs and citations are my own work, produced without any help from AI tools or LLMs.

\nocite{*}
\printbibliography

\end{document}